\documentclass{amsart}
\usepackage{amsmath}
\usepackage{amssymb}
\usepackage{mathrsfs}
\usepackage{enumitem}
\usepackage{amscd}
\usepackage{epsfig}
\usepackage{amsxtra}
\usepackage{pifont}
\usepackage{mathabx}
\usepackage{MnSymbol}
\usepackage{accents}
\usepackage{scalerel,stackengine}
\usepackage{xcolor}
\usepackage{extarrows}
\usepackage{graphicx}
\usepackage{float}

\usepackage{hyperref}
\hypersetup{
    colorlinks=true,
    allcolors=blue
}

\stackMath

\newcommand\reallywidehat[1]{%
\savestack{\tmpbox}{\stretchto{%
  \scaleto{%
    \scalerel*[\widthof{\ensuremath{#1}}]{\kern-.6pt\bigwedge\kern-.6pt}%
    {\rule[-\textheight/2]{1ex}{\textheight}}%WIDTH-LIMITED BIG WEDGE
  }{\textheight}%
}{0.5ex}}%
\stackon[1pt]{#1}{\tmpbox}%
}

\newcommand\reallywidecheck[1]{%
\savestack{\tmpbox}{\stretchto{%
  \scaleto{%
    \scalerel*[\widthof{\ensuremath{#1}}]{\kern-.6pt\bigwedge\kern-.6pt}%
    {\rule[-\textheight/2]{1ex}{\textheight}}%WIDTH-LIMITED BIG WEDGE
  }{\textheight}%
}{0.5ex}}%
\stackon[1pt]{#1}{\scalebox{-1}{\tmpbox}}%
}

\allowdisplaybreaks
\newcommand{\supp}{\mbox{\rm supp}}

\newcommand{\RR}{{\mathbb R}}

\newcommand{\CC}{{\mathbb C}}

\newcommand{\SSS}{\mathbb S}

\newcommand{\cM}{{\mathcal M}}

\newcommand{\eps}{\varepsilon}

\newcommand{\dd}{\mbox{\rm d}}

\newcommand{\Cu}{C_{\mathsf{u}}}
\newcommand{\Cc}{C_{\mathsf{c}}}

\newcommand{\Cz}{C^{}_{0}}

\DeclareMathOperator{\SE}{SE}
\DeclareMathOperator{\SO}{SO}

\newcommand{\ts}{\hspace{0.25ex}}

\newcommand{\exend}{\hfill$\Diamond$}

\newcommand{\deq}{:=}

\numberwithin{equation}{section}

\newtheorem{theorem}{Theorem}[section]
\newtheorem{lemma}[theorem]{Lemma}

\newtheorem{corollary}[theorem]{Corollary}
\newtheorem{fact}[theorem]{Fact}

\theoremstyle{definition}
\newtheorem{quest}[theorem]{Question}
\newtheorem{definition}[theorem]{Definition}

\newtheorem{remark}[theorem]{Remark}

\newcommand{\XX}{\mathbb X}
\newcommand{\XXp}{{\mathbb X_{\mathsf{pin}}}}
\newcommand{\m}{\mathsf{m}}

\newcommand{\customtheoremname}{}
\newtheorem*{customtheoreminner}{\customtheoremname}

\newenvironment{customtheorem}[2]
  {\renewcommand{\customtheoremname}{#1~#2}%
   \begin{customtheoreminner}}
  {\end{customtheoreminner}}

\usepackage[T1]{fontenc}
\begin{document}
\title{The pinwheel tiling is strongly mixing}

\author{Emily R. Korfanty}
\address{Department of Mathematical and Statistical Sciences, University of Alberta, Edmonton, AB,  T6G 2G1, Canada \\
}
\email{ekorfant@ualberta.ca}
\urladdr{}

\author{Nicolae Strungaru}
\address{Department of Mathematics and Statistics, MacEwan University \\
10700 -- 104 Avenue, Edmonton, AB, T5J 4S2, Canada\\
and \\
Institute of Mathematics ``Simon Stoilow''\\
Bucharest, Romania}
\email{strungarun@macewan.ca}
\urladdr{https://sites.google.com/macewan.ca/nicolae-strungaru/home}

\begin{abstract}
In this paper, we show that any rotationally invariant measure on~$\RR^d$ in dimensions $d\geq 2$ is a nearly Rajchman measure. As a consequence we get that if a  dynamical system $(X, \SE(d))$ with $d \geq 2$ is such that $(X, \RR^d)$ is uniquely ergodic, then $(X, \RR^d)$ is strong mixing. In particular, the pinwheel tiling is strong mixing.
\end{abstract}

\maketitle

\section{Introduction}

\begin{figure}[H]
    \centering
    \includegraphics[width=0.33\textwidth]{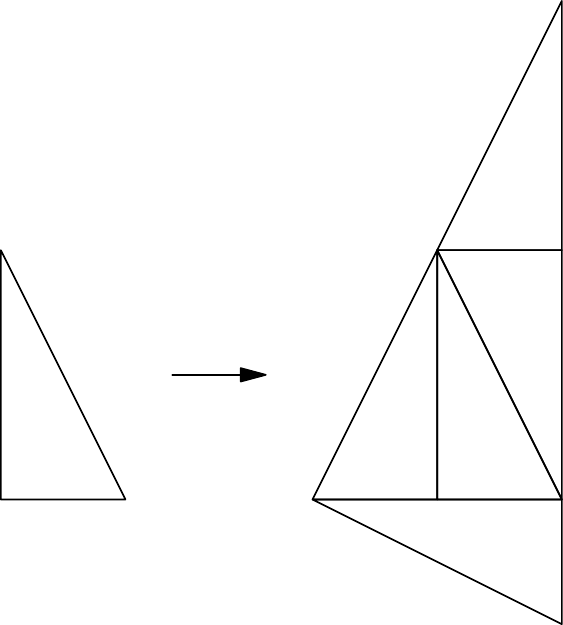}
    \bigskip
    \caption{The pinwheel substitution.}
    \label{fig:pinwheelSubstitution}
\end{figure}

Constructed by John Conway (see \cite{Rad}), the pinwheel tiling of the plane has many intriguing properties. It is a tiling of the plane by right triangles with side lengths $1,2,\sqrt{5}$, produced by a simple substitution rule (see Figure~\ref{fig:pinwheelSubstitution}), with the property that the tiles appear in infinitely many orientations.

In particular, the pinwheel tiling does not have \emph{finite local complexity (FLC)} under the translation action of $\RR^2$, but does have FLC under the action of the special Euclidean group $\SE(2)$, i.e., the subgroup of the Euclidean group consisting of all chirality preserving rotations and translations.

One important property of the pinwheel tiling is the fact that the orientations of the tiles distribute uniformly on the unit circle \cite{Rad95} (compare \cite[Theorem~3.1]{MPS}), a property often referred to as \emph{statistical circular symmetry}. In fact, there are many similar tilings with statistical circular symmetry; see \cite[Theorem 6.1]{Frea} and \cite[Theorem 4.1]{Freb}, as well as \cite{DSW,FHG,Sad98}.

It is well known that the tiling space $\XXp$ of the pinwheel tiling is invariant under rotations, and hence under the actions of both $\RR^2$ and $\SE(2)$.
It is also uniquely ergodic under both actions \cite{Rad95} (compare \cite[Theorem~6.3]{FR}). It follows that the diffraction measure \cite{MPS} is rotationally invariant. Moreover, for each rotationally invariant $f \in L^2(\XXp, \m)$, the spectral measure $\rho_f$ is rotationally invariant. Very little is known beyond that, and the nature of the spectrum is still unknown.

It follows from \cite{Rad95}  that the system $\XXp$ is weak mixing with respect to both~$\RR^2$ and $\SE(2)$. The following question (compare \cite[Open Questions]{KSS} and \cite{Cla}) remains open:

\begin{quest} \cite[Problem~37]{ABD} Is the pinwheel tiling strongly mixing? Is it topologically mixing?
\end{quest}

Interestingly, this question has been open for over two decades, and was a key topic of discussion in a 2003 workshop \cite{Banff}.  It has been a long-held hope within the community that, by answering this question, one might learn something new about the diffraction of the pinwheel tiling.

In this paper, we finally resolve this question by proving the following.
\begin{customtheorem}{Theorem}{\ref{thm:pin}} The dynamical system $(\XXp, \RR^2)$ is strongly mixing.
\end{customtheorem}

\begin{customtheorem}{Corollary}{\ref{cor:pin}} The dynamical system $(\XXp, \RR^2)$ is topologically mixing.
\end{customtheorem}

However, the methods by which we achieve these results do not rely on features specific to the pinwheel tiling.  Instead, we find that these properties follow from unique ergodicity and rotational invariance.
We achieve the results in two steps. First, we prove the following more general result about the Fourier transform of rotationally invariant measures, which is the main result in this paper.

\begin{customtheorem}{Theorem}{\ref{thm:nrm}} Let $\mu$ be a finite positive measure on $\RR^d$ for $d\geq 2$. If $\mu$ is rotationally invariant, then the following limit exists and
\begin{equation}\label{eq1}
\lim_{\|t\| \to \infty} \widehat{\mu}(t)=\mu(\{ 0 \})\ts .
\end{equation}
\end{customtheorem}

A finite measure satisfying \eqref{eq1} is called \emph{nearly Rajchman measure} \cite{Kor}.
The notion of a nearly Rajchman measure offers a convenient extension of the classical notion of Rajchman measures, which are named after the early work of Rajchman \cite{Raj1928,Raj1929}.  For an overview of the theory of Rajchman measures, we refer the reader to \cite{Lyo1995}.  For a detailed analysis of the properties of such measures, see \cite{Kor}.

It was shown in \cite{Kor} that whenever a rotationally invariant measure is concentrated on spheres, it is nearly Rajchman; the above result extends this by showing that all rotationally invariant measures in $\RR^2$ are nearly Rajchman. This result easily extends to infinite measures, which we discuss in Section~\ref{sub:nearly_rajchman_measures}.

As an immediate consequence of Corollary~\ref{thm:nrm}, we get the following general result concerning rotationally invariant systems, which directly implies that the pinwheel tiling is strongly mixing. This result seems to be a particular case of \cite[Theorem 1.4]{CCLTV} for the pair $(\SE(d), \RR^d)$.

\begin{customtheorem}{Theorem}{\ref{thm:sm}} Let $\XX$ be a dynamical system of translation-bounded measures in~$\RR^d$. If $(\XX, \RR^d)$ is uniquely ergodic and $\XX$ is invariant under rotations, then $\XX$ is strongly mixing.
\end{customtheorem}

This paper is organized as follows. In Section~\ref{sect:prel} we review some well known definitions and properties needed in the paper, and prove a simple but technical result (Lemma~\ref{lemma4}). In Section~\ref{sub:nearly_rajchman_measures}, we review the notion of nearly Rajchman measures and prove our main result, i.e., that every rotationally invariant measure is nearly Rajchman. As an application, in Section~\ref{sec:pinwheel_tiling_is_strong_mixing}, we show that if a dynamical system is rotationally invariant and uniquely ergodic under the translation action of $\RR^d$, then it is strongly mixing. In particular, we get that the pinwheel tiling is strongly mixing.

\section{Preliminaries}\label{sect:prel}

Throughout the paper, we denote by $\SE(d)$ the special Euclidean group in $d$ dimensions.  We will always assume that $d\geq 2$. The elements of $\SE(d)$ consist of mappings of the form
\[
  S : \RR^d \to \RR^d\ts , \qquad x \mapsto S(x) = Rx-t \ts ,
\]
for some fixed translation $t \in \RR^d$ and some fixed rotation
\[
  R \in \SO(d) \deq  \{ U \in \mathcal{M}_d(\RR) \, : \, U^TU=I, \det(U)=1 \}\ts .
\]
Moreover, there is a natural embedding of $\RR^d$ into $\SE(d)$, where a point $t \in \RR^d$ is mapped to the operator $\tau_t$ corresponding to translation by $t$, given by
\[
\tau_t(x)=x-t \ts ,
\]
for all $x \in \RR^d$.

\subsection{Functions and measures}

As usual, we denote by~$\Cu(\RR^d)$ the space of uniformly continuous and bounded functions on $\RR^d$. This is a Banach space with respect to the sup norm
\[
    \| f \|_\infty \deq \sup\{ |f(x)| \, : \,  x \in \RR^d \}\ts .
\]
We denote by $\Cc(\RR^d)$ the subspace of $\Cu(\RR^d)$ consisting of compactly supported continuous functions. The closure of $\Cc(\RR^d)$ in $(\Cu(\RR^d), \| \cdot \|_\infty)$ is the space
\[
\Cz(\RR^d) \deq \bigg\{ f \in \Cu(\RR^d) : \lim_{\| x\| \to \infty} f(x)=0 \bigg\} \ts ,
\]
i.e., the space of continuous functions vanishing at infinity.

By a \emph{(Radon) measure}, we shall mean a linear functional
\[
L : \Cc(\RR^d) \to \CC \ts ,
\]
with the property that, for each compact set $K$, there exists a constant $a_K$ such that
\[
\left| L(\varphi) \right| \leq a_k \| \varphi \|_\infty \ts ,
\]
for all $\varphi \in \Cc(\RR^d)$ with $\supp(\varphi) \subseteq K$.
The space of Radon measures is denoted by $\cM(\RR^d)$. It is usually equipped with the \emph{vague topology}, which is the weak* topology associated with the duality $\Cc(\RR^d)^*=\cM(\RR^d)$. More precisely, we say that a net $L_\alpha$ of measures in  $\cM(\RR^d)$ converges vaguely to $L \in \cM(\RR^d)$ if
\[
\lim_\alpha L_\alpha(\varphi) =L(\varphi) \ts ,
\]
for all $\varphi \in \Cc(\RR^d)$.

\smallskip
It follows from the Riesz--Representation theorem \cite[Thm.~2.14]{Rud87} that a linear functional~${L:\Cc(\RR^d) \rightarrow \CC}$ is a positive Radon measure if and only if there exists a positive regular Borel measure $\mu$ on $\RR^d$ such that
\[
L(\varphi) = \int_{\RR^d} \varphi(t) \dd \mu(t)\ts .
\]
Furthermore, a linear functional $L : \Cc(\RR^d) \to \CC$ is a Radon measure if and only if it is a linear combination of positive Radon measures (compare \cite[Appendix C1]{RS}). Below, we will simply write $\mu$ instead of $L$ for a measure and write $\int_{\RR^d} \varphi(t) \ts  \dd t$ or~$\mu(\varphi)$ instead of $L(\varphi)$.

\smallskip
Any measure $\mu$ gives rise \cite{Ped} to a unique positive measure $|\mu|$ with the property that, for all $\varphi \in \Cc(\RR^d)$ with $\varphi \geq 0$, we have
\[
|\mu|(\varphi) = \sup\{ \left| \mu(\psi)\right| \, : \, \psi \in \Cc(\RR^d), \ |\psi| \leq \varphi \}\ts .
\]
The measure $|\mu|$ is called the \emph{total variation measure of $\mu$.}

\medskip
The natural translation action
\[
\tau_t f(x):= f(x-t)\ts ,
\]
of $\RR^d$ on $\Cu(\RR^d)$ naturally extends to measures via
\[
\tau_{t}(\mu)(\varphi) := \mu(\tau_{-t} \varphi)\ts ,
\]
for all $\varphi \in \Cc(\RR^d)$.

\subsection{Dynamical systems}

Let $G$ be a Hausdorff locally compact abelian group. First, we recall that a \emph{topological dynamical system} refers to a continuous action
\[
\alpha : G \times X \to X\ts ,
\]
of $G$ on a metrizable and compact space $X$. We denote this dynamical system by the pair $(X, G)$.

Let us now fix a topological dynamical $(X, \SE(d))$. Then, each~${S \in \SE(d)}$ induces an isometric isomorphism $U_S: C(X) \to C(X)$ of the space $C(X)$ of continuous functions on $X$, defined via
\[
  U_S(f)(x) \deq f(\alpha\ts (S^{-1}, \ts x))\ts ,
\]
for all $x \in X$.

By the Riesz--Representation theorem, we can extend the isomorphism~$U_S$ to a mapping~${S: \cM(X) \to \cM(X)}$
on the space $\cM(X)$ of finite complex-valued measures on $X$, where $\m \in \cM(X)$ is mapped to the measure $S.\m$, defined by
\[
  S.\m (f) \deq \m((U_{S})^{-1} f)=\m(U_{S^{-1}} f)\ts ,
\]
for all $f \in C(X)$.

Next, the embedding $\RR^d \hookrightarrow \SE(d)$
induces a new dynamical system $(X  ,\RR^d)$. If~$\m \in \cM(X)$ is any measure which is invariant under the translation action of $\RR^d$,
then for each $t \in \RR^d$, the mapping $U_{\tau_t}$ corresponding to the translation $\tau_t$ extends to an isometry
\[
T_t: L^2(X, \m) \to L^2(X, \m)\ts ,
\]
defined via
\[
  T_t(f)(x) = f(\alpha\ts (-t, x))\ts ,
\]
for all $f \in L^2(X, \m)$ and all $x \in X$.

Now, by the Stone spectral theorem, each element $f \in L^2(X, \m)$ induces a positive measure $\rho_f$ on $\RR^d$ with the property that, for all $t \in \RR^d$, we have
\[
  \langle T_t f, f \rangle =\int_{\RR^d} e^{2 \pi i s \cdot t} \ts  \dd \rho_f(s) = \reallywidecheck{\rho_f}(t)\ts .
\]
Moreover, each Borel set $B \subseteq \RR^d$ induces a projection $P_B : L^2(X,\m) \to L^2(X,\m)$ satisfying
\begin{equation}\label{eq:projection}
  \rho_f(B)= \langle P_Bf, f \rangle = \| P_Bf\|_2^2\ts ,
\end{equation}
for all $f \in L^2(X,\m)$. For further details on the Stone spectral theorem, we refer the reader to \cite[Section~36E]{Loo53} or \cite[Theorem~D.3.1]{BHV2008}.

As a consequence of \eqref{eq:projection}, we get that
\[
\rho_f(\{0\})= \| P_0 f \|_2^2
\]
where $P_0 : L^2(X, \m) \to L^2(X, \m)$ is the orthogonal projection on the $0$-eigenspace
\[
E_0 \deq  \{ f \in L^2(X, \m) : T_t f=f \ \text{for all}\ t \in \RR^d \}\ts .
\]
Observe that if $\m$ is ergodic, then $E_0= \mbox{Span} \{ 1_X \}$; this gives us the following well known fact.

\begin{fact}\label{fact1} If $\m \in \cM(X)$ is an ergodic probability measure, then we have
\[
\rho_f(\{0\})= \left| \int_X f(x) \, \dd   \m(x) \right|^2\ts ,
\]
for all $f \in L^2(X, \m)$.
\end{fact}

Next, consider an arbitrary measure $\m \in \cM(X)$.  Recall that, given $S \in \SE(d)$, we have a corresponding pushforward measure $S.\m$ given by
\[
S.\m(f)= \m(U_{S^{-1}} f)\ts .
\]
In particular, consider the measure $R.\m$ for a rotation $R \in \SE(d)$.  Since $R$ is a rotation, we have that
\[
    U_R T_t = T_{Rt} U_R\ts ,
\]
holds for all $t \in \RR^d$, where $Rt$ denotes the result of applying $R$ to $t$.  This immediately gives us the following.

\begin{lemma}\label{lem1} Let $(X, \SE(d))$ be a topological dynamical system.  Let $\m \in \cM(X)$ and let $R \in \SE(d)$ be any rotation.
If $\m$ is an $\RR^d$-invariant probability measure, then so is $R.\m$.
\end{lemma}

\begin{corollary}\label{cor2} Let $(X, \SE(d))$ be a topological dynamical system. Assume that the system~${(X, \RR^d)}$ is uniquely ergodic with unique ergodic measure $\m$.
Then the following statements hold:
\begin{itemize}
  \item[(a)] The measure $\m$ is invariant under rotations.
  \item[(b)] For all $f \in L^2(X, \m)$ and all rotations $R \in \SE(d)$, we have
  \[
  R\rho_f = \rho_{U_{R}f}\ts .
  \]
  \item[(c)] If $f \in L^2(X, \m)$ is invariant under rotations, then so is $\rho_f$.
\end{itemize}
\end{corollary}

\begin{proof}
It follows immediately from Lemma~\ref{lem1} that (a) holds.

To show (b), let $f \in L^2(X, \m)$, let $R \in \SE(d)$ be a rotation, and let $t \in \RR^d$. Then we have the following:
\[
R\ts \reallywidecheck{\rho_f}(t) \, = \, \reallywidecheck{\rho_f}(R^{-1}t) \, = \, \langle T_{R^{-1}t} f, f \rangle \, = \, \langle U_R T_{R^{-1}t} f, U_R f \rangle \,= \, \langle T_{t}  U_R f, U_R f \rangle \,\reallywidecheck{\rho_{U_Rf}}(t) \ts .
\]
Since rotations commute with the (inverse) Fourier transform, the claim follows.

It follows trivially from (b) that (c) also holds.
\end{proof}

\subsection{Translation bounded measures and Delone sets}

Next, we recall that a measure $\mu$ is called \emph{translation bounded} (or shift bounded) \cite{ARMA1,BF}, if for each compact set $K \subseteq \RR^d$, we have
\[
\| \mu \|_K \deq \sup_{t \in \RR^d} \left| \mu \right|(t+K) < \infty\ts .
\]
The space of translation-bounded measures is denoted by $\cM^\infty(\RR^d)$.

\begin{remark} By \cite{BM}, for $\mu \in \cM(\RR^d)$ the following are equivalent:
\begin{itemize}
    \item[(i)] The measure $\mu$ is translation bounded.
    \item[(ii)] There exists a precompact Borel set $B$ with nonempty interior such that~${\| \mu \|_B < \infty}$.
    \item[(iii)] For all precompact Borel sets $B$ with nonempty interior, we have~${\| \mu \|_B < \infty}$.
\end{itemize}
Moreover, if $B$ is a
precompact Borel set with nonempty interior, then $\|\cdot \|_B$ is a norm on $\cM^\infty(\RR^d)$, and different such Borel sets define equivalent norms. \exend
\end{remark}

\smallskip

With this, we have the following theorem.
\begin{theorem}\cite[Theorem~2]{BL} Let $C >0$ and let $V \subseteq \RR^d$ be any open precompact set. Then, the set
\[
\mathcal{M}_{C,V} := \{ \mu \in \cM^\infty(\RR^d) \, : \, \| \mu \|_V \leq C \}
\]
is vaguely compact, metrizable and $\RR^d$-invariant. In particular, the pair $(\cM_{C,V}, \RR^d)$ is a topological dynamical system. \qed
\end{theorem}

This has the following immediate consequence:

\begin{corollary} Let $\XX \subseteq \mathcal{M}_{C,V}$ be vaguely closed and $\RR^d$-invariant. Then $(\XX, \RR^d)$ is a dynamical system.
In particular, for each $\mu \in \cM^\infty(\RR^d)$, the set
\[
\XX(\mu) := \overline{ \{\tau_t \mu :t \in \RR^d\}} \subseteq \mathcal{M}_{\| \mu \|_V,V}
\]
induces a dynamical system $(\XX(\mu), \RR^d)$.
\end{corollary}

\bigskip

Let us now briefly review the dynamical systems associated with tilings. We will review the approach via Delone sets, and refer the reader to \cite[Section~2]{Frank} for the equivalent approach using tiling spaces.

Fix $r>0$. Recall that $\Lambda \subseteq \RR^d$ is called  \emph{$r$-uniformly discrete}  if, for all $x,y \in \Lambda$ with $x \neq y$, we have $\| x-y\| \geq r$.
We denote the set of all $r$-uniformly discrete point sets in $\RR^d$ by $\mathcal{D}_r(\RR^d)$.
Then, we have a mapping $\delta: \mathcal{D}_r(\RR^d) \to \cM^\infty(\RR^d)$ given by
\[
\delta(\Lambda) \deq \delta_{\Lambda} = \sum_{x \in \Lambda} \delta_x\ts ,
\]
assigning to each set $\Lambda$ its Dirac comb $\delta_\Lambda$. The topology induced on $\mathcal{D}_r(\RR^d)$ by the vague topology via this embedding is called the \emph{local rubber topology}; see \cite[Def.~4]{BL} and compare \cite{TAO,LS03,RW}.

This gives us the following theorem:
\begin{theorem}\cite[Lemma~2, Proposition~4]{BL} For all $r>0$, the set $\mathcal{D}_r(\RR^d)$ is $\RR^d$-invariant and compact in the local rubber topology, i.e.,~${(\mathcal{D}_r(\RR^d), \RR^d)}$ is a topological dynamical system.

In particular, for each $\Lambda \in \mathcal{D}_r(\RR^d)$, the closure $\XX(\Lambda)$ of $\{ t+ \Lambda : t \in \RR^d\}$ in the local rubber topology gives rise to a topological dynamical system
\[
(\XX(\Lambda), \RR^d)\ts .
\]
\end{theorem}

For the pinwheel tiling of the plane,  let $\Lambda$ be the corresponding Delone set of fixed points of the inflation mapping; see \cite{MPS} for details.
Then, we define
\[
\XX_{\mathsf{pin}} := \XX (\Lambda)\ts .
\]
It is well known that $\XX_{\mathsf{pin}}$ is invariant under rotations.

\subsection{A short lemma}

Next, we prove the following simple but technical lemma, which is necessary to prove our main result.

\begin{lemma}\label{lemma4} Let $f \in \Cz(\RR)$ and let $\mu$ be a finite measure on $\RR^d$. Consider the function $g: \RR^d \to \CC$ defined via
\[
g(x)= \int_{\RR^d} f( \|x \| \cdot  \|y \|) \, \dd \mu(y)\ts .
\]
If $\mu(\{ 0 \})=0$, then
\[
\lim_{\|x\| \to \infty} g(x) = 0\ts .
\]
\end{lemma}
\begin{proof}
Let $\eps >0$. Since $f \in \Cz(\RR)$ there exists some $R'>0$ such that, for all $t \geq R'$ we have
\[
|f(t)| < \frac{\eps}{2  |\mu|(\RR^d)+1}\ts .
\]
Since $\mu(\{ 0 \})=0$,
by the outer regularity of $|\mu|$ there exists some $\delta$ such that
\[
|\mu|(B_\delta)< \frac{\eps}{2 \|f \|_\infty+1}\ts .
\]
Let $R\deq  \frac{R'}{\delta}$.
Then, for all $ x,y \in \RR^d$ with $\| x\| \geq R$ and $\| y \| \geq \delta$ we have
\[
|f( \|x \| \cdot  \|y \|)|< \frac{\eps}{2  |\mu|(\RR^d)+1} \, .
\]
Therefore, for all $ x\in \RR^d$ with $\| x\| \geq R$  we have
\begin{align*}
  |g(x)| & = \left|\int_{\RR^d} f( \|x \| \cdot  \|y \|) \dd \mu(y) \right|  \\
 &\leq \left|\int_{B_\delta} f( \|x \| \cdot  \|y \|) \dd \mu(y) \right|+\left|\int_{\RR^d \backslash B_\delta} f( \|x \| \cdot  \|y \|) \dd \mu(y) \right| \\
 &\leq \| f \|_\infty |\mu|(B_\delta) +  \frac{\eps}{2  |\mu|(\RR^d)+1}  |\mu|(\RR^d) < \eps\ts . \qedhere
\end{align*}
\end{proof}

\begin{corollary}\label{cor1}
Let $f \in \Cz(\RR)$ and let $\mu$ be a finite measure on $\RR^d$. Consider the function~${g: \RR^d \to \CC}$ defined via
\[
g(x)= \int_{\RR^d} f( \|x \| \cdot  \|y \|) \dd \mu(y)\ts .
\]
Then
\[
\lim_{\|x\| \to \infty} g(x) = f(0) \mu(\{0 \})\ts .
\]
\end{corollary}
\begin{proof}
This follows from Lemma~\ref{lemma4} applied to the measure  $\nu\deq  \mu - \mu(\{0 \}) \delta_0$.
\end{proof}

\section{Nearly Rajchman measures and the main theorem}\label{sub:nearly_rajchman_measures}

In this section, we briefly review the concept of nearly Rajchman measures as introduced in \cite{Kor}.  We then prove our main theorem, i.e., that every rotationally invariant measure is nearly Rajchman.

\begin{definition}\label{def:nr}
\leavevmode
\begin{enumerate}
  \item[(a)] A finite measure $\mu$ on $\RR^d$ is called a \emph{nearly Rajchman measure} if the following limit exists
\[
\lim_{\|t\| \to \infty} \widehat{\mu}(t) \ts .
\]
\item[(b)] A measure $\mu$ on $\RR^d$ is \emph{nearly Rajchman} if, for all~${\varphi \in \Cc(\RR^d)}$, the finite measure $\varphi \mu$ is nearly Rajchman.
\end{enumerate}
\end{definition}

%\begin{remark}
%If the limit in Definition~\ref{def:nr}~(a) is zero, then $\mu$ is a Rajchman measure.  Similarly, in Definition~\ref{def:nr}~(b), if the measure $\varphi \mu$ is Rajchman for all~${\varphi \in \Cc(\RR^d)}$, then we say that $\mu$ is Rajchman. \exend
%\end{remark}

Note that the definition of an infinite nearly Rajchman measure does not require the measure to be Fourier transformable. However, in the Fourier transformable case, we point out that a nearly Rajchman measure is the sum of a Dirac measure at $0$ with a measure that has Fourier transform vanishing at infinity \cite[Lemma~4.22,~Proposition~5.9]{Kor}.  See \cite{ARMA1} and \cite{TAO2} for the theory of Fourier transformable measures, and \cite{SS2019} for background on measures vanishing at infinity.
We will need the following results.

\begin{lemma}[{\cite[Proposition~5.4]{Kor}}]\label{lemkor} A  measure $\mu$ on $\RR^d$ is nearly Rajchman  if and only if the following limit exists and \pushQED{\qed}
\[
\lim_{\|t\| \to \infty} \widehat{\mu}(t) = \mu(\{0\})\ts . \qedhere
\]
\end{lemma}

\begin{remark}
Lemma~\ref{lemkor} also implies that a finite measure $\mu$ is nearly Rajchman if and only if the measure $\mu- \mu(\{0\}) \delta_0$ is Rajchman. \exend
\end{remark}

\begin{lemma}[{\cite[Proposition~5.5]{Kor}}]\label{lemkor2} Let $\mu$ be a finite nearly Rajchman measure and let $\nu$ be a finite measure such that $\nu  \ll  \mu$. Then
$\nu$ is nearly Rajchman.
\qed
\end{lemma}

Now, we prove our main result. To make the proof easier to follow, we first prove it for $d=2$, and then prove it in general.

\begin{theorem}[Main Theorem]\label{lem2} Let $\mu$ be a finite measure on $\RR^d$ with $d\geq 2$. If $\mu$ is rotationally invariant, then $\mu$ is nearly Rajchman.
\end{theorem}

\begin{proof}
First, note that since $\mu$ is rotationally invariant, we have that $\widehat{\mu}$ is also rotationally invariant. Therefore, for all $t, \xi \in \RR^d$ with $\| t \|= \|\xi\|$, we have
\[
\widehat{\mu}(t) \, = \, \widehat{\mu}(\xi) \, = \, \int_{\RR^d} e^{2 \pi i s \cdot \xi} \ts \dd \mu(s)\ts .
\]
To make the presentation easier to follow, we start by looking at the case $d=2$, and then we cover the general case. The case $d=2$ is simpler since $\SO(2)$ can be identified with the unit circle.

\medskip
\noindent \underline{The particular case $d=2$:}
\smallskip

\noindent For each $0 \leq \theta \leq 2 \pi$, denote by $R_\theta$ the rotation in $\RR^2$ by $\theta$.  Then, we have
\[
\widehat{\mu}(t)=\int_{\RR^d} e^{-2 \pi i s \cdot R_\theta t} \ts \dd \mu(s)\ts ,
\]
for all $t \in \RR^2$.
Integrating from $0$ to $2 \pi$ and applying Fubini's theorem, we get
\begin{align*}
\widehat{\mu}(t) &= \frac{1}{2 \pi} \int_0^{2 \pi} \int_{\RR^2} e^{-2 \pi i s \cdot R_\theta t} \dd \mu(s)  \ts \dd \theta \\
 %  & = \frac{1}{2 \pi} \int_0^{2 \pi} \int_{\RR^2}e^{2 \pi i s \cdot R_\theta t} \ts \dd \mu(s)  \dd \theta\\
  &=\int_{\RR^2} \int_0^{2 \pi} \frac{1}{2 \pi}  e^{-2 \pi i s \cdot R_\theta t} \ts  \dd \theta \dd \mu(s) = \int_{\RR^2} J_0(2 \pi \|t\| \cdot \|s\|) \ts \dd \mu(s)\ts .
\end{align*}
Since $J_0(0)=1$ and $J_0 \in  \Cz(\RR)$, it follows from Corollary~\ref{cor1} that
\[
\lim_{\|t\| \to \infty} \widehat{\mu}(t) = \mu(\{0\})\ts .
\]

\medskip

\noindent \underline{The general case $d \geq 2$:}
\smallskip

\noindent Let $\sigma_d$ be the usual surface measure on the $d$-dimensional sphere
\[
\SSS_R^d\deq \{ x \in \RR^d : \|x\|=R \} \ts ,
\]
of radius $R = \|t \|$. By Fubini's theorem, we have
\begin{align*}
\widehat{\mu}(t) \cdot \frac{2 \pi^\frac{d}{2} \| t \|^{d-1}}{\Gamma(\tfrac{d}{2})} = \int_{\SSS_R^d} \widehat{\mu}(t) \dd \sigma_d(\xi)  & =\int_{\SSS_R^d}  \int_{\RR^d} e^{-2 \pi i \xi \cdot s} \dd \mu(s) \ts \dd \sigma_d(\xi) \\
 & = \int_{\RR^d}\int_{\SSS_R^d}  e^{-2 \pi i \xi \cdot s} \dd \sigma_d(\xi) \ts \dd \mu(s)\\
  & = \int_{\RR^d} \frac{2 \pi \| t \|^\frac{d}{2}}{\|s\|^\frac{d-2}{2}} J_{\frac{d-2}{2}}(2 \pi \|t \| \cdot \|s \|) \ts  \dd \mu(s)  \ts .
\end{align*}
Therefore, we obtain
\[
\widehat{\mu}(t)=\Gamma(\tfrac{d}{2}) \int_{\RR^d} \frac{J_{\frac{d-2}{2}}(2 \pi \|t \| \cdot \|s \|) }{ \left(\pi  \| t \| \cdot \| s \| \right)^\frac{d-2}{2}} \ts  \dd \mu(s)\,.
\]
Next, define the function $f : \RR \rightarrow \RR$ by
\[
f(x) \deq  \begin{cases} \displaystyle
 \frac{J_{\frac{d-2}{2}}(2 \pi |x| ) }{ \left(\pi  |x|\right)^\frac{d-2}{2}} &\mbox{ if  } x \neq 0 \vspace{2ex}\\
 \displaystyle \frac{1}{\Gamma(\tfrac{d}{2})}&\mbox{ if } x =0\ts .
 \end{cases}
\]
It is well known that
\[
  \lim_{x \to 0} f(x) \, = \, \frac{1}{\Gamma(\frac{d}{2})}=f(0) \ts ,
\]
and that $\lim_{x \to \infty} f(x) \, = \, 0$.  The limit at zero follows from the Taylor series expansion of the Bessel function, and the limit at infinity follows from its asymptotic expansion; see, for example, Sections~3.1 and~7.21 in \cite{Wat1944}, respectively.
Therefore, by Corollary~\ref{cor1} we have
\[
\lim_{\|t\| \to \infty} \widehat{\mu}(t) =\frac{\Gamma(\frac{d}{2})}{\Gamma(\frac{d}{2})}  \cdot \mu(\{0\})=\mu(\{0\})\ts ,
\]
as desired.
\end{proof}

As a consequence, we get the following.
\begin{corollary}\label{thm:nrm} Let $d \geq 2$ and let $\mu$ be a finite rotationally invariant measure on~$\RR^d$. Then the following limit exists and \pushQED{\qed}
\[
\lim_{\|t\| \to \infty} \widehat{\mu}(t)=\mu(\{ 0 \})\ts . \qedhere
\]
\end{corollary}

It is easy to see that Theorem~\ref{lem2} and Corollary~\ref{thm:nrm} extend to infinite measures. Since the technique for doing so is the same as in the proof of \cite[Proposition~8.2]{Kor}, we leave the details as an exercise for the reader.

\begin{theorem}
Let $d \geq 2$ and let $\mu$ be a Radon measure on $\RR^d$. If $\mu$ is rotationally invariant, then $\mu$ is nearly Rajchman. \qed
\end{theorem}

% \begin{proof}
% Let $\varphi \in \Cc(\RR^d)$. Then, there exists some $\psi \in \Cc(\RR^d)$ so that
% $\psi$ is rotationally invariant and
% \[
% |\varphi| \leq \psi \ts .
% \]
% This gives
% \[
% \varphi \mu  \ll  \psi \mu\ts .
% \]
% Now, $\psi \mu$ is a finite rotationally invariant measure and hence it is nearly Rajchman by Lemma~\ref{lem2}. The claim follows from Lemma~\ref{lemkor2}.
% \end{proof}

We also emphasize that, in the case of rotationally invariant and Fourier transformable measures, we get that both the measure and its Fourier transform are nearly Rajchman.  Indeed, since the Fourier transform of functions in $L^1(\RR^d)$ commutes with rotations in $\SO(d)$, it is a straightforward exercise to show that the Fourier transform of a rotationally invariant measure $\mu$ is again rotationally invariant.  Thus, we have the following.

\begin{corollary}
Let $d \geq 2$ and let $\gamma$ be a Fourier transformable Radon measure on~$\RR^d$. If $\gamma$ is rotationally invariant, then both $\gamma$ and $\reallywidehat{\gamma}$ are nearly Rajchman measures. \qed
\end{corollary}

\begin{remark}
More generally, one can show the following.  Let $\gamma$ be a rotationally invariant tempered measure.  If the the Fourier transform of $\gamma$ as a tempered distribution is a measure, then both $\gamma$ and $\widehat{\gamma}$ are nearly Rajchman measures. \exend
\end{remark}

%Consider a dynamical system $(X, \RR^d)$ and let $\m$ be a $\RR^d$ invariant measure on $X$. Since $X$ is compact and metrizable, $L^2(X, \m)$ is separable. Therefore, by \cite[Theorem~1]{LW} there exists some $f \in L^2(X, \m)$ such that for all $g \in L^2(X,\m)$ we have
%\[
%\rho_g  \ll  \rho_f\ts .
%\]

%\begin{definition} Consider a dynamical system $(X, \RR^d)$ and a $\RR^d$-invariant measure $\m$ on $X$. We say that $\rho_f$ is of \emph{maximal spectral type} if for all $g \in L^2(X, \m)$ we have
%\[
%\rho_g  \ll  \rho_f\ts .
%\]
%\end{definition}

%By the above, there exists some $f \in L^2(X,\m)$ such that $\rho_f$ is of maximal spectral type.

%Let us next focus on the case $d=2$. We can now prove the following result. The much more technical extension to $d \geq 3$ is covered in the appendix.
% \subsection{Fourier transformable tempered measures}

% We now extend Lemma~\ref{lem2} and Corollary~\ref{thm:nrm} to the setting of infinite measures, extending the result in \cite[Proposition~8.2]{Kor}.  By infinite measures, we mean the following class of linear functionals, which are important to the mathematical theory of diffraction; see \cite{}

% by which we mean the following class of linear functionals.

\section{The pinwheel tiling is strongly mixing}\label{sec:pinwheel_tiling_is_strong_mixing}

In this section, we deduce from Theorem~\ref{lem2} a general fact about rotationally invariant dynamical systems, which will then give us that the pinwheel tiling is strongly mixing.

\begin{lemma}\label{lemm1} Let $\mu$ be a positive and finite measure on $\RR^d$ with the property that, for each Borel set $B \subseteq \RR^d$, the map
\[
\SO(d) \ni R \mapsto R.\mu(B)=\mu(R^{-1}(B)) \in [0,\infty)  \ts ,
\]
is continuous. Then, there exists some finite rotationally invariant measure $\nu$ on~$\RR^d$ such that
\[
\mu  \ll  \nu\ts .
\]
In particular, the measure $\mu$ is nearly Rajchman.
\end{lemma}

\begin{proof}
The main idea is to define the measure $\nu$ to be the average of the measures~${R \mu}$ over $R \in \SO(d)$. Note that when $d=2$, the group $\SO(2)$ is just the unit circle, which is abelian, but when $d \geq 3$, the group $\SO(d)$ is nonabelian.  To make the proof easier to follow, we first present a simple argument for the case $d=2$, and then observe that the same approach works in all dimensions $d \geq 2$.

\smallskip
\noindent \underline{The particular case $d=2$:}
\smallskip

\noindent For $0 \leq \theta \leq 2 \pi$,  denote by $R_\theta : \RR^2 \to \RR^2$ the usual rotation operator by angle $\theta$.
Then, we define the measure $\nu$ by
\[
\nu (\varphi) \deq  \frac{1}{2 \pi} \int_{0}^{2 \pi} \int_{\RR^2} \varphi(R_\theta x) \ts \dd \mu(x)  \dd \theta\ts ,
\]
for all $\varphi \in \Cc(\RR^2)$.
It is obvious from the definition that $\nu$ is rotationally invariant.

Now, let $B \subseteq \RR^2$ be a Borel set such that $\nu(B)=0$.
We aim to show that we also get $\mu(B)=0$.  To this end, observe that
\[
0 \, = \, \nu(B) \, =\,  \frac{1}{2 \pi} \int_{0}^{2 \pi} \int_{\RR^2} 1_B(R_\theta x ) \ts \dd \mu(x) \dd \theta \, =\,  \frac{1}{2 \pi} \int_{0}^{2 \pi} \mu( R_{-\theta} (B)) \ts \dd \theta\ts .
\]
Since the function $\theta \mapsto \mu( R_{-\theta} (B))$ is continuous and positive, we get
\[
\mu( R_{-\theta} (B)) =0\ts ,
\]
for all $\theta \in [0,2\pi]$.
Setting $\theta=0$, we obtain $\rho_f(B)=0$.
This shows that $\mu \ll \nu$.

\medskip
\noindent \underline{The general case $d \geq 2$:}
\smallskip

\noindent Recall that, for $d \geq 2$, the group $\SO(d)$ is compact. Therefore, it admits a unique probability left-invariant Haar measure $\theta$, which is also the unique probability right-invariant Haar measure.

We define the measure $\nu$ by
\[
\nu (\varphi) \deq  \int_{\SO(d)} \int_{\RR^d} \varphi( Rx ) \dd \mu(x) \dd \theta(R)\ts .
\]
for all $\varphi \in \Cc(\RR^d)$.
Again, we see that $\nu$ is rotationally invariant.

Next, let $B \subseteq \RR^d$ be a Borel set such that $\nu(B)=0$.
Then, exactly as in the case for $d = 2$, we have
\[
0 \, = \, \nu(B) \, = \, \int_{SO(d)}\int_{\mathbb R^d}
1_B(Rx)\,\dd\mu(x)\,\dd\theta(R) \, = \, \int_{\SO(d)}
\mu(R^{-1}B)\ts \dd\theta(R) \ts .
\]
Since the map $R \to \mu(R^{-1} B)$ is positive and continuous, and since $\theta$ has full support in $\SO(d)$, we get $\mu(B)=0$ in the same way as before.
This shows that $\mu  \ll  \nu$.

The last claim follows from Lemma~\ref{lemkor2}.
\end{proof}

Next, we prove the following general fact about uniquely ergodic systems.

\begin{theorem}\label{thm-main} Let $(X, \SE(d))$ be a dynamical system such that $(X, \RR^d)$ is uniquely ergodic. Then, the system $(X, \RR^d)$ is strongly mixing.
\end{theorem}
\begin{remark}
This result can also be obtained from the relative Howe–Moore property for the pair
\[
(\SE(d),\mathbb R^d)\ts ,
\]
see \cite[Theorem 1.4]{CCLTV}. Instead, we offer a direct proof based on the Fourier transforms of rotationally invariant measures, as follows. \exend
\end{remark}
\begin{proof}
Let $f \in L^2(X,\m)$ be arbitrary. Then, the spectral measure $\rho_f$ is positive.
Fix a Borel set $B \subseteq \RR^d$. By
Corollary~\ref{cor2}~(b) we have
\[
\rho_f(R^{-1}B)= \rho_{U_Rf}(B)=\| P_{B} U_{R} f \|_2^2\ts .
\]
Now, for all $R, S \in \SO(d)$ we have
\[
\|P_{ B} U_{R} f - P_{ B} U_{S} f\|_2 \leq \|U_{R}f - U_{S}f\|_2\ts .
\]
Thus, the strong continuity of the unitary representation implies that the mapping from $\SO(d)$ to $[0,\infty)$ defined by
\[
R \mapsto \rho_{f}  ( R^{-1}B) \ts ,
\]
is continuous. It now follows from Lemma~\ref{lemm1} that the measure $\rho_f$ is nearly Rajchman.  Then, Fact~\ref{fact1} and Lemma~\ref{lemkor} imply that
\[
\lim_{\|t\| \to \infty} \reallywidecheck{\rho_f}(t) \, = \,   \lim_{\|t\| \to \infty} \reallywidehat{\rho_f}(-t)=\rho_{f}(\{0\}) \,  = \, \left| \int_{X} f(x) \dd \m(x)\right|^2\ts .
\]
The claim follows, compare \cite[Proposition A.1]{Kor}.
\end{proof}

As consequence, we get the following results.

\begin{theorem}\label{thm:sm} Let $\XX$ be a dynamical system of translation bounded measures in~$\RR^d$. If $(\XX, \RR^d)$ is uniquely ergodic and if $\XX$ is invariant under rotations, then
$\XX$ is strongly mixing.
\end{theorem}

\begin{theorem}\label{thm:pin} The dynamical system $(\XXp, \RR^2)$ is strongly mixing.
\end{theorem}

Recall that if a system is both minimal and strongly mixing, then it must be topologically mixing (see for example \cite[Page~3]{KSS}).  Thus, we also get:

\begin{corollary}\label{cor:pin} The dynamical system $(\XXp, \RR^2)$ is topologically mixing.
\end{corollary}

\medskip

Finally, we get the following as an immediate consequence of \cite[Proposition~6.2,~Theorem~6.3]{FR}; we refer the reader to \cite[Definition~2.1]{FR} for the definition of \emph{dense tile orientation}.

\begin{theorem} Let $d\geq 2$ and let $\sigma$ be a primitive self-similar substitution on a finite set of prototiles in $\mathbb R^d$. Assume that $\sigma$ has finite local complexity with respect to $\SE(d)$, that $\sigma$ has dense tile orientations with respect to $SO(d)$, and that each prototile has a finite symmetry group with a common fixed point in its interior.

Then $(\XX_\sigma,\mathbb R^d)$ is uniquely ergodic and strongly mixing with respect to its unique invariant probability measure.
\end{theorem}
\begin{proof} By \cite[Proposition 6.2]{FR}, the substitution admits a structure-preserving prototile decoration. Consequently, by \cite[Theorem 6.3]{FR}, the system $(X_\sigma,\mathbb R^d)$ is uniquely ergodic. The strongly mixing property follows from Theorem~\ref{thm-main}.
\end{proof}

\section*{Acknowledgment}

N.S. was supported by the NSERC Discovery grant 2024-04853, and he is grateful for the support.

\section*{AI use}
The proof of Theorem~\ref{thm:pin} via the Howe--Moore property in \cite[Theorem~1.4]{CCLTV} was suggested by ChatGPT. This inspired further lines of inquiry, and further conversations with ChatGPT, trying to understand this approach. Based on these discussions, the authors realized that the argument, beyond the Howe--Moore property, can be (greatly) simplified for $G=\RR^d$.  This lead to the new, much stronger result  Theorem~\ref{lem2}, from which Theorem~\ref{thm:pin} follows trivially. AI was not used in the writing of the paper.

\end{document}